\documentclass[12pt,a4paper]{article}
\usepackage[utf8]{inputenc}
\usepackage{amsmath, amssymb, amsthm, verbatim, hyperref}
\usepackage{mathrsfs}
\usepackage[dvipsnames]{xcolor}
\usepackage{ragged2e}
\usepackage{marginnote}
\usepackage{enumerate}
\usepackage{makecell}
\usepackage{longtable}
\usepackage{epsfig}
\usepackage{tikz}
\usepackage{ytableau}
\usepackage{hyperref}
\usepackage{caption}
\usepackage{subcaption}
\hypersetup{hidelinks}
\usepackage{fancyvrb}
\usepackage{tikz-cd}
\usepackage[left=2.50cm, right=2.50cm, top=2.00cm, bottom=2.00cm]{geometry}
\usetikzlibrary {arrows.meta}
\usepackage{ifthen}

\newcommand{\dottedlines}[2]{%
    \foreach \i in {1,...,#1}{%
        \draw[dotted] (0,{#1-\i}) -- (#2,{#1-\i});
    }%
}

\newcommand{\verticals}[4]{%
    \foreach \i in {#3}{%
        \draw[thick, color=#4] ({#1-0.5},{#2-\i}) -- ({#1-0.5},{#2-\i-1});
    }%
}

\makeatletter
\newcommand{\numberlist}[2]{%
    \begingroup
    \def\n{0}%
    \@for\entry:=#2\do{%
        \edef\n{\the\numexpr\n+1\relax}%
    }%
    \foreach \entry [count=\i from 1] in {#2}{%
        \node at (#1,{\n-\i}) {$\entry$};
    }%
    \endgroup
}
\makeatother

\makeatletter
\newcommand{\coloreduncross}[5]{%
    \foreach \strandcolor [count=\i from 1] in {#5}{%
        \def\upperarc{0}%
        \def\lowerarc{0}%
        \def\crossdown{0}%
        \def\crossup{0}%
        \@for\k:=#3\do{%
            \ifnum\k=\i\relax
                \def\upperarc{1}%
            \fi
            \ifnum\k=\numexpr\i-1\relax
                \def\lowerarc{1}%
            \fi
        }%
        \@for\k:=#4\do{%
            \ifnum\k=\i\relax
                \def\crossdown{1}%
            \fi
            \ifnum\k=\numexpr\i-1\relax
                \def\crossup{1}%
            \fi
        }%
        \ifnum\crossdown=1
            \draw[thick, color=\strandcolor]
                (#1,{#2-\i}) -- ({#1+1},{#2-\i-1});
        \else\ifnum\crossup=1
            \draw[thick, color=\strandcolor]
                (#1,{#2-\i}) -- ({#1+1},{#2-\i+1});
        \else\ifnum\upperarc=1
            \draw[thick, color=\strandcolor]
                (#1,{#2-\i})
                .. controls ({#1+0.25},{#2-\i})
                         and ({#1+0.25},{#2-\i-0.35})
                .. ({#1+0.5},{#2-\i-0.35})
                .. controls ({#1+0.75},{#2-\i-0.35})
                         and ({#1+0.75},{#2-\i})
                .. ({#1+1},{#2-\i});
        \else\ifnum\lowerarc=1
            \draw[thick, color=\strandcolor]
                (#1,{#2-\i})
                .. controls ({#1+0.25},{#2-\i})
                         and ({#1+0.25},{#2-\i+0.35})
                .. ({#1+0.5},{#2-\i+0.35})
                .. controls ({#1+0.75},{#2-\i+0.35})
                         and ({#1+0.75},{#2-\i})
                .. ({#1+1},{#2-\i});
        \else
            \draw[thick, color=\strandcolor]
                (#1,{#2-\i}) -- ({#1+1},{#2-\i});
        \fi\fi\fi\fi
    }%
}
\makeatother

\definecolor{goodgreen}{rgb}{0.01, 0.75, 0.24}

\theoremstyle{plain}

\newtheorem{thm}{Theorem}[section]
\newtheorem{prop}[thm]{Proposition}
\newtheorem{cor}[thm]{Corollary}
\newtheorem{lemma}[thm]{Lemma}
\newtheorem{conjecture}[thm]{Conjecture}

\theoremstyle{definition}
\newtheorem{definition}[thm]{Definition}
\newtheorem{example}[thm]{Example}
\theoremstyle{remark}

\newcommand{\ZZ}{\mathbb{Z}}

\newcommand{\CC}{\mathbb{C}}

\title{\vspace{-1em} 
\textbf{Stembridge's Monomial Characters Conjecture for Two-Row Partitions}}
\author{\vspace{-2em} \\
Adhitya Mangudy Venkata Ganesh\thanks{\href{mailto:adhitya@mit.edu}{adhitya@mit.edu}. Massachusetts Institute of Technology, Cambridge, MA.}, Son Nguyen\thanks{\href{mailto:sonnvt@mit.edu}{sonnvt@mit.edu}. Massachusetts Institute of Technology, Cambridge, MA.}}
\date{\vspace{-3em}}

\allowdisplaybreaks

\begin{document}
\ytableausetup{centertableaux}

\maketitle

    \begin{abstract}
        Stembridge's conjecture, which states that monomial characters are positive when evaluated on products of certain elements in $\CC[S_n]$, is a long-standing open problem. We show that we can reduce the conjecture to products of $1+s_{i}$. Then, using McDonough--Pylyavskyy--Wang's diagrammatic approach, we prove this conjecture for two-row partitions.
    \end{abstract}

\tableofcontents

%--------------------------------------------------

\section{Introduction}

    Immanants are generalizations of determinant and permanent by replacing the sign and trivial characters with some functions $f:\CC[S_n] \rightarrow \CC$. For instance, one can use irreducible characters of $S_n$ and obtain irreducible character immanants. These immanants was first introduced by Littlewood \cite{littlewood1940the} and studied extensively  by Goulden--Jackson \cite{goulden1992immanants}, Greene \cite{greene1992proof}, Stembridge \cite{stembridge1991immanant} and Haiman \cite{haiman1993hecke}. They are known to have nice positivity properties: they are positive on totally nonnegative matrices (TNN) and are Schur positive on Jacobi--Trudi matrices (SNN).

    It is natural to ask whether these properties extend to virtual characters, which are integer linear combinations of irreducible characters. In fact, in \cite{stembridge1991immanant,stembridge1992some} Stembridge already conjectured that these properties hold for monomial character immanants. More than 30 years later, this is still open! This is, perhaps, not too surprising because one can show that Stembridge's TNN conjecture is the strongest possible for TNN class immanants. In other words, a class immanant is TNN only if it is equal to a nonnegative linear combination of monomial immanants.

    Monomial characters are virtual characters defined by
    \[
    \phi^\lambda: w \mapsto \langle m_\lambda,p_{c(w)} \rangle.
    \]
    For $1\leq i < j \leq n$, let $x_{ij}$ be the sum of all permutations $w\in S_n$ that fix every $k\notin \{i,i+1,\ldots,j\}$. For example, in $S_4$,
    \[
    x_{24} = 1234 + 1324 + 1243 + 1342 + 1423 + 1432.
    \]
    Let $\Pi_n$ be the set of all finite products of $x_{ij}$'s, including the void product which equals the identity permutation. We will often omit the subscript $n$ if the context is clear. As remarked by Stembridge in \cite{stembridge1991immanant}, to prove TNN, it suffices to prove the following conjecture.

    \begin{conjecture}[{\cite[Conjecture 5.1]{stembridge1992some}}]\label{conj:stembridge}
        For all partitions $\lambda$ of $n$ and $\pi\in \Pi_n$,
        \[
        \phi^\lambda(\pi) \geq 0.
        \]
    \end{conjecture}

    \begin{example}\label{ex:easy}
        When $\lambda = (n)$, we have $m_{(n)} = p_{(n)}$, so $\phi^\lambda(w) = n$ if $w$ is an $n$-cycle and $0$ otherwise. Thus, $\phi^\lambda(\pi)$ is always nonnegative. When $\lambda = (1^n)$, we have $\phi^\lambda$ is the sign character, so $\phi^\lambda(x_{ij}) = 0$ for all $i,j$.
    \end{example}

    One notable special case is when $\pi = x_{12}x_{23}\cdots x_{n-1,n}$. This was proved by Stembridge \cite{stembridge1992eulerian} via Stembridge's code. A diagrammatic proof can be seen in \cite{mcdonough2024stanley}. Perhaps the most well-known special case of Conjecture \ref{conj:stembridge} is the Stanley--Stembridge conjecture \cite[Conjecture 5.5]{stanley1993on}. Before this conjecture was solved by Hikita \cite{hikita2024proof}, it was one of the deepest conjectures in modern algebraic combinatorics. Several connections between this conjecture and other areas are known such as cohomology rings of Hessenberg varieties \cite{shareshian2016chromatic}, Kazhdan--Lusztig theory \cite{haiman1993hecke}, Macdonald polynomials \cite{haglund2020macdonald}, and  LLT polynomials \cite{alexandersson2018llt}.

    Our first main result reduces Conjecture \ref{conj:stembridge} to products of simple transpositions.

    \begin{thm}\label{thm:reduction}
        The probability of any $w\in S_n$ appearing in the product $[x_{12}x_{23}\cdots x_{n-1,n}]^k$ approaches $\dfrac{1}{n!}$ as $k \rightarrow \infty$. In other words,
        \[
        [x_{12}x_{23}\cdots x_{n-1,n}]^k = O(x_{1n}).
        \]
    \end{thm}

    Theorem \ref{thm:reduction} says that one can replace any $x_{ij}$ with $j - i \geq 2$ by sufficiently many copies of $x_{i,i+1}\cdots x_{j-1,j}$.

    \begin{cor}
        It suffices to prove Conjecture \ref{conj:stembridge} for products of simple transpositions $x_{i,i+1}$'s.
    \end{cor}

    Let us quickly mention known special cases. As in Example \ref{ex:easy}, this is known when $\lambda$ is a single row or column. When $\lambda$ has at most two columns, a formula for the monomial immanant was given by \cite{clearman2011path} via Temperley--Lieb immanants. Pylyavskyy recently proved the case when $\lambda$ has at most four columns using annular webs \cite{pylyavskyy2026cylindrical}. In this paper, we take on the case when $\lambda$ has two rows.

    \begin{thm}\label{thm:n-k,k}
        Conjecture \ref{conj:stembridge} is true for two-row partitions $\lambda = (n-k,k)$.
    \end{thm}

\section*{Acknowledgement}

    We thank Pavlo Pylyavskyy for introducing the problem and diagrammatic approach to us. We thank Sylvester Zhang for many helpful conversations on this topic. We thank Yuxuan Sun for sharing with us the code used to compute the $h$-expansion.

\section{Background}

    Let $\rho:S_n \rightarrow \operatorname{GL}(V)$ be a representation of the symmetric group of $S_n$. Then its character is
    \[
    \chi_\rho : w \mapsto \operatorname{Tr}(\rho(w)).
    \]
    Recall that the irreducible representations of $S_n$ are indexed by partitions of $n$. For a partition $\lambda$ of $n$, we denote by $\chi^\lambda$ the character of the corresponding irreducible representation.

    Let $\Lambda$ be the ring of symmetric functions. We refer the readers to \cite{stanley1999enumerative} for more background. Here, we would like to recall the main bases for $\Lambda$: monomial $\{ m_\lambda\}$, power-sum $\{p_\lambda\}$, elementary $\{e_\lambda\}$, complete homogeneous $\{h_\lambda\}$, and Schur $\{s_\lambda\}$. There is also the Hall inner product on $\Lambda$, which is defined by
    \[
    \langle s_\lambda,s_\mu \rangle = \delta_{\lambda\mu},
    \]
    or equivalently,
    \[\langle m_\lambda,h_\mu \rangle = \delta_{\lambda\mu},\quad\text{or}\quad \langle p_\lambda,p_\mu \rangle = \delta_{\lambda\mu} z_\lambda.
    \]
    Recall that if $\lambda$ has $a_i$ parts of $i$, then $z_\lambda = \prod_{r\geq1}r^{a_r}a_r!$.

    \begin{definition}\label{def:virtual-char}
        A \textit{virtual character} is an integer linear combination of irreducible characters. Our main concern is monomial virtual characters, which are define by
        \[
        \phi^\lambda: w \mapsto \langle m_\lambda,p_{c(w)} \rangle,
        \]
        where $c(w)$ is the cycle type of $w$.
    \end{definition}

    Recall the Frobenius characteristic map that sends $\chi^\mu$ to $s_\mu$. Definition \ref{def:virtual-char} means that this map sends $\phi^\lambda$ to $m_\lambda$. Let $K_{\mu\lambda}$ be the Kostka number counting semistandard tableaux of shape $\mu$ and content $\lambda$. Since
    \[
    s_\mu = \sum_\lambda K_{\mu\lambda}m_\lambda,
    \]
    we have
    \[
    \chi^\mu = \sum_\lambda K_{\mu\lambda}\phi^\lambda.
    \]
    Thus, Conjecture \ref{conj:stembridge} implies that $\chi^\mu(\pi) \geq 0$ for all partitions $\mu$ and $\pi \in \Pi$. This was first conjectured by Goulden--Jackson \cite{goulden1992immanants} and resolved by Greene \cite{greene1992proof}.

    Recall also that
    \[
    h_\lambda = \sum_\mu K_{\mu\lambda}s_\mu,
    \]
    so
    \begin{equation}\label{eq:h-to-s}
        \sum_\lambda \phi^\lambda h_\lambda = \sum_{\lambda,\mu} \phi^\lambda K_{\mu,\lambda}s_\mu = \sum_\mu \chi^\mu s_\mu.
    \end{equation}
    On the other hand, recall that
    \[
    \sum_\mu \dfrac{\chi^\lambda(\mu)}{z_{\mu}}p_\mu = s_\lambda,
    \]
    so
    \[
    \sum_\lambda \chi^\lambda(\nu) s_\lambda = \sum_{\lambda,\mu} \dfrac{\chi^\lambda(\mu)\chi^\lambda(\nu)}{z_\mu} p_\mu.
    \]
    Note that
    \[
    \sum_\lambda \chi^\lambda(\mu)\chi^\lambda(\nu) = \delta_{\mu\nu} z_\mu,
    \]
    so
    \begin{equation}\label{eq:p-to-s}
        \sum_\lambda \chi^\lambda(\nu) s_\lambda = p_\nu.
    \end{equation}
    Combining (\ref{eq:h-to-s}) and (\ref{eq:p-to-s}), we have
    \[
    p_\nu = \sum_\lambda \phi^\lambda(\nu)h_\lambda.
    \]
    Define the function $F:\CC[S_n]\rightarrow \Lambda$ by
    \[
    F: \sum_w a_w w \mapsto \sum_w a_w p_{c(w)}.
    \]
    Then, proving that $\phi^\lambda(\pi)\geq 0$ for all partitions $\lambda$ is equivalent to proving that $F(\pi)$ is $h$-positive.

    \begin{conjecture}\label{conj:Fpi-hpos}
        For all $\pi\in \Pi$, we have $F(\pi)$ is $h$-positive.
    \end{conjecture}

    \begin{example}
        Conjecture \ref{conj:Fpi-hpos} is true for all single products $x_{ij}$. In fact, let $k = j-i+1$, one can check that $F(x_{ij}) = k!h_{(k,1^{n-k})}$
    \end{example}

    \begin{example}
        Let $\pi = x_{12}x_{23}\in \Pi_3$, then
        \[
        \pi = 123 + 213 + 132 + 231.
        \]
        Thus,
        \[
        F(\pi) = p_{(1,1,1)} + 2p_{(2,1)} + p_{(3)} = h_{(2,1)} + 3h_{(3)}.
        \]
    \end{example}

\section{Proof of Theorem \ref{thm:reduction}}

    Let us warm up by showing a special case of Theorem \ref{thm:reduction} when $n = 3$. In this case,
    \[
    x_{12}x_{23} = 123 + 213 + 132 + 231 = x_{13} -  (312 + 321).
    \]
    In addition, one can check that
    \[
    N[x_{13} - (312 + 321)]x_{12}x_{23} = (4N-1)x_{13} - (312 + 321).
    \]
    Hence,
    \[
    (x_{12}x_{23})^k = N(k) x_{13} - (312 + 321),
    \]
    where $N(k)\rightarrow\infty$ as $k \rightarrow \infty$. This proves Theorem \ref{thm:reduction} for $n = 3$.

    \begin{proof}[Proof of Theorem \ref{thm:reduction}]
        Let $V$ be a real vector space with basis $\{e_w:w\in S_n\}$. We view each $x_{ij}$ as a (normalized) linear transformation that sends a basis
        \[
        e_\pi \mapsto \dfrac{1}{(j-i+1)!}\sum_{w\in x_{ij}\pi} e_w.
        \]
        Then, each row and column in $x_{ij}$ sums to $1$, so it is a doubly stochastic matrix. The product of doubly stochastic matricies is still doubly stochastic, and so $A:= x_{12}x_{23}\dots x_{n-1, n}$ is doubly stochastic.

        Next, observe that $A$ is a semi-positive matrix, i.e. some power $A^m$ of $A$ has all positive entries, since every $w\in S_n$ shows up in $(x_{12}x_{23}\dots x_{n-1, n})^{\binom{n}{2}}$. Finally, by \cite[Theorem 2.1]{baik2003limit}, $\lim_{k\rightarrow\infty} A^k$ is the matrix with all equal entries.
    \end{proof}

\section{Proof of Theorem \ref{thm:n-k,k}}

    Now we prove Theorem \ref{thm:n-k,k}. Let us fix
    \[
    \pi = x_{i_1,i_1+1}\cdots x_{i_\ell,i_\ell+1}.
    \]
    First, we recall the following.

    \begin{lemma}\label{lem:coef-comp}
        The coefficient of $h_{n-k,k}$ is given by
        \[
        [h_{n-k,k}] = \begin{cases}
            (n-k)k[p_{n-k,k}] - n[p_n] &\quad n-k \neq k,\\
            (n-k)k[p_{n-k,k}] - \dfrac{n}{2}[p_n] &\quad n-k = k.
        \end{cases}
        \]
    \end{lemma}

    We will use the following diagrammatic approach, inspired by \cite{mcdonough2024stanley}. First, we start with $n$ strands. For each term $x_{i_j,i_j+1}$ in a product $\pi$, we draw a vertical segment between row $i_j$ and $i_j+1$. Next, we start with $n$ strands on $n$ rows. At each vertical segment, the two strands can either cross or not. We call such configuration \textit{tangles}, and let $T_\pi$ be the set of all tangles. Note that $|T_\pi| = 2^\ell$. Given a tangle $t$, its permutation $w(t)$ is the order of the strands at the end. Then, we have
    \[
    F(\pi) = \sum_{t\in T_\pi} p_{w(t)}.
    \]
    Finally, given a tangle $t$, its \textit{cylinder} $\Bar{t}$ can be obtained by concatenate infinitely many copies of $t$, indexed by $\ZZ_{>0}$.

    \begin{example}\label{ex:tangle}
        Here is a tangle for $\pi = x_{12}x_{34}x_{23}x_{34}$ with permutation $w(t) = 1423$
        \[
        \begin{tikzpicture}
            \dottedlines{4}{3}
            \verticals{1}{4}{1,3}{black}
            \verticals{2}{4}{2}{black}
            \verticals{3}{4}{3}{black}
            \coloreduncross{0}{4}{1}{3}{red,blue,green,orange}
            \coloreduncross{1}{4}{}{2}{red,blue,orange,green}
            \coloreduncross{2}{4}{3}{}{red,orange,blue,green}
            \numberlist{3.5}{1,4,2,3}
            \numberlist{-0.5}{1,2,3,4}
        \end{tikzpicture}.
        \]
        Its cylinder is
        \[
        \begin{tikzpicture}
            \draw[dotted] (0,0) -- (11,0);
            \draw[dotted] (0,1) -- (11,1);
            \draw[dotted] (0,2) -- (11,2);
            \draw[dotted] (0,3) -- (11,3);
            
            \draw[dotted] (0,0) -- (0,3);
            \draw[dotted] (3,0) -- (3,3);
            \draw[dotted] (6,0) -- (6,3);
            \draw[dotted] (9,0) -- (9,3);
            \node at (1.5,-0.5) {$m=1$};
            \node at (4.5,-0.5) {$m=2$};
            \node at (7.5,-0.5) {$m=3$};

            \node[color = white] at (-2,0) {};
        
            \verticals{1}{4}{1,3}{black}
            \verticals{2}{4}{2}{black}
            \verticals{3}{4}{3}{black}
            \coloreduncross{0}{4}{1}{3}{red,blue,green,orange}
            \coloreduncross{1}{4}{}{2}{red,blue,orange,green}
            \coloreduncross{2}{4}{3}{}{red,orange,blue,green}

            \verticals{4}{4}{1,3}{black}
            \verticals{5}{4}{2}{black}
            \verticals{6}{4}{3}{black}
            \coloreduncross{3}{4}{1}{3}{red,orange,blue,green}
            \coloreduncross{4}{4}{}{2}{red,orange,green,blue}
            \coloreduncross{5}{4}{3}{}{red,green,orange,blue}

            \verticals{7}{4}{1,3}{black}
            \verticals{8}{4}{2}{black}
            \verticals{9}{4}{3}{black}
            \coloreduncross{6}{4}{1}{3}{red,green,orange,blue}
            \coloreduncross{7}{4}{}{2}{red,green,blue,orange}
            \coloreduncross{8}{4}{3}{}{red,blue,green,orange}
        \end{tikzpicture}.
        \]
    \end{example}

    Now we will construct the injection for the proof. Let us first work with the generic case when $n-k\neq k$. Let
    \[
    A = \{(t,i)\in T_\pi \times [n]: c(w(t)) = (n)\}
    \]
    and
    \[
    B = \{(t,a,b) \in T_\pi \times [n]^2:c(w(t)) = (n-k,k),~\text{$a$ in the $k$-cycle, $b$ in the $(n-k)$-cycle} \}.
    \]
    By Lemma \ref{lem:coef-comp}, to prove that $[h_{n-k,k}] \geq 0$, we need to construct an injection $\psi:A \hookrightarrow B$. We construct $\psi$ as follows.

    \begin{enumerate}
        \item For $(t,i)\in A$, let $w =w(t)$ and $j = w^k(i)$.
        \item In $\Bar{t}$, start with strands $i$ and $j$ at the beginning of copy $1$ and travel rightward until the first time they meet the same vertical segment. Suppose this happens in the $m$th copy.
        \item At this vertical segment, if the two strands cross, then uncross them, and vice versa. Let $t'$ be the new tangle.
        \item In $\Bar{t'}$, start at the vertical segment from the previous step in copy $m$ and travel leftward back to the beginning of copy $1$. Let $a$ and $b$ be the rows at the end, and suppose $a$ is in the $k$-cycle, then $\psi(t,i) = (t',a,b)$.
    \end{enumerate}

    \begin{example}
        Let $\pi = x_{12}x_{34}x_{23}x_{34}$ as in Example \ref{ex:tangle} and $k = 1$. Let $t$ be the following tangle
        \[
        \begin{tikzpicture}
            \dottedlines{4}{3}
            \verticals{1}{4}{1,3}{black}
            \verticals{2}{4}{2}{black}
            \verticals{3}{4}{3}{black}
            
            \coloreduncross{0}{4}{3}{1}{red,blue,green,orange}
            \coloreduncross{1}{4}{}{2}{blue,red,green,orange}
            \coloreduncross{2}{4}{}{3}{blue,green,red,orange}
            \numberlist{3.5}{2,3,4,1}
            \numberlist{-0.5}{1,2,3,4}
        \end{tikzpicture}
        \]
        with $w = (1234)$. Let $i = 2$, then $j = w(2) = 3$. The cylinder $\Bar{t}$ is
        \[
        \begin{tikzpicture}
            \draw[dotted] (0,0) -- (11,0);
            \draw[dotted] (0,1) -- (11,1);
            \draw[dotted] (0,2) -- (11,2);
            \draw[dotted] (0,3) -- (11,3);
            
            \draw[dotted] (0,0) -- (0,3);
            \draw[dotted] (3,0) -- (3,3);
            \draw[dotted] (6,0) -- (6,3);
            \draw[dotted] (9,0) -- (9,3);

            \node[color = white] at (-2,0) {};
            
            \verticals{1}{4}{1,3}{black}
            \verticals{2}{4}{2}{black}
            \verticals{3}{4}{3}{black}
            \node at (1.5,-0.5) {$m=1$};
            \node at (4.5,-0.5) {$m=2$};
            \node at (7.5,-0.5) {$m=3$};
            \numberlist{-0.5}{1,2,3,4}
            
            \coloreduncross{0}{4}{3}{1}{red,blue,green,orange}
            \coloreduncross{1}{4}{}{2}{blue,red,green,orange}
            \coloreduncross{2}{4}{}{3}{blue,green,red,orange}
            
            \verticals{4}{4}{3}{black}
            \verticals{4}{4}{1}{cyan}
            \verticals{5}{4}{2}{black}
            \verticals{6}{4}{3}{black}
            
            \coloreduncross{3}{4}{3}{1}{blue,green,orange,red}
            \coloreduncross{4}{4}{}{2}{green,blue,orange,red}
            \coloreduncross{5}{4}{}{3}{green,orange,blue,red}
            
            \verticals{7}{4}{1,3}{black}
            \verticals{8}{4}{2}{black}
            \verticals{9}{4}{3}{black}
            
            \coloreduncross{6}{4}{3}{1}{green,orange,red,blue}
            \coloreduncross{7}{4}{}{2}{orange,green,red,blue}
            \coloreduncross{8}{4}{}{3}{orange,red,green,blue}
        \end{tikzpicture}.
        \]
        Strands $2$ and $3$ first meet at the cyan segment in copy $2$. Here, they cross, so we uncross them and obtain $t'$
        \[
        \begin{tikzpicture}
            \dottedlines{4}{3}
            \verticals{1}{4}{1,3}{black}
            \verticals{2}{4}{2}{black}
            \verticals{3}{4}{3}{black}
            
            \coloreduncross{0}{4}{1,3}{}{red,blue,green,orange}
            \coloreduncross{1}{4}{}{2}{red,blue,green,orange}
            \coloreduncross{2}{4}{}{3}{red,green,blue,orange}
            \numberlist{3.5}{1,3,4,2}
            \numberlist{-0.5}{1,2,3,4}
        \end{tikzpicture}
        \]
        with $w(t') = (1)(234)$. The cylinder $\Bar{t'}$ is
        \[
        \begin{tikzpicture}
            \draw[dotted] (0,0) -- (11,0);
            \draw[dotted] (0,1) -- (11,1);
            \draw[dotted] (0,2) -- (11,2);
            \draw[dotted] (0,3) -- (11,3);
            
            \draw[dotted] (0,0) -- (0,3);
            \draw[dotted] (3,0) -- (3,3);
            \draw[dotted] (6,0) -- (6,3);
            \draw[dotted] (9,0) -- (9,3);

            \node[color = white] at (-2,0) {};
            
            \verticals{1}{4}{1,3}{black}
            \verticals{2}{4}{2}{black}
            \verticals{3}{4}{3}{black}
            \node at (1.5,-0.5) {$m=1$};
            \node at (4.5,-0.5) {$m=2$};
            \node at (7.5,-0.5) {$m=3$};
            \numberlist{-0.5}{1,2,3,4}
            
            \coloreduncross{0}{4}{1,3}{}{red,blue,green,orange}
            \coloreduncross{1}{4}{}{2}{red,blue,green,orange}
            \coloreduncross{2}{4}{}{3}{red,green,blue,orange}
            
            \verticals{4}{4}{3}{black}
            \verticals{4}{4}{1}{cyan}
            \verticals{5}{4}{2}{black}
            \verticals{6}{4}{3}{black}
            
            \coloreduncross{3}{4}{1,3}{}{red,green,orange,blue}
            \coloreduncross{4}{4}{}{2}{red,green,orange,blue}
            \coloreduncross{5}{4}{}{3}{red,orange,green,blue}
            
            \verticals{7}{4}{1,3}{black}
            \verticals{8}{4}{2}{black}
            \verticals{9}{4}{3}{black}
            
            \coloreduncross{6}{4}{1,3}{}{red,orange,blue,green}
            \coloreduncross{7}{4}{}{2}{red,orange,blue,green}
            \coloreduncross{8}{4}{}{3}{red,blue,orange,green}
        \end{tikzpicture}.
        \]
        Here, we start also at the cyan segment and travel backward. The rows at the beginning are $3$ and $1$, so $a = 1$ and $b = 3$.
    \end{example}

    \begin{prop}\label{prop:defined}
        The map $\psi$ is well-defined.
    \end{prop}

    \begin{proof}
        First, it is not hard to check that strands $i$ and $j$ have to meet at some vertical segment. In fact, because $c(w(t)) = (n)$, the two strands have to actually cross at some point.

        Next, we show that $c(w(t')) = (n-k,k)$. Suppose that, in $\Bar{t}$, strands $i$ and $j$ first meet at the vertical segment $s$ in copy $m$. In $\Bar{t'}$, let $a$ and $b$ be the new strands at this segment $s$ in copy $m$ such that $a$ enters $s$ at the same row as $i$ and hence exits at the same row as $j$. We will show that $a$ is in a $k$-cycle, and $b$ is in an $(n - k)$-cycle. As $j = w(t)^k(i)$ and hence $i = w(t)^{n-k}(j)$, it suffices to show one of the statements, and the other follows similarly. We will show that $a$ is in a $k$-cycle by showing that $a$ repeats itself after $k$ copies, and $k$ is the minimum such value.
        
        To show this, it suffices to show that in $\Bar{t'}$, the first time after copy $m$ that strand $a$ exits $s$ at the same row again is in copy $m + k$. Recall that at $s$, both $a$ and $j$ exits in row $r+1$, but they enters at different rows. WLOG, suppose $j$ enters in row $r$, and $a$ enters in row $r+1$, and they both exits in row $r+1$. After this, their paths coincide until they hit $s$ again.

        In $\Bar{t}$, $j$ only repeats after $n$ copies, so $j$ will hit $s$ in row $r$ for the first time in copy $m+n$. However, since $j = w(t)^k(i)$, $j$ will hit $s$ sooner in row $r+1$ in copy $m+k$. Thus, in $\Bar{t'}$, $a$ will also hit $s$ for the first time in copy $m+k$ and exits in row $r+1$, so $a$ repeats itself after $k$ copies as desired.
    \end{proof}

    \begin{prop}\label{prop:inject}
        The map $\psi$ is an injection.
    \end{prop}
    
    \begin{proof}
        Suppose $\psi(t, i) = (t', a, b)$, and suppose again that, in $\Bar{t}$, strands $i$ and $j$ first meet at the vertical segment $s$ in copy $m \leq n$. Also, WLOG, suppose that at $s$, $i$ and $a$ enter in row $r$, and $j$ and $b$ enter in row $r+1$. Note that since this is the first time $i$ and $j$ meet in $\Bar{t}$, so before $s$, $i$ is always above $j$.
        
        It suffices to show that in $\Bar{t'}$, $a$ and $b$ also first meet at $s$ in copy $m$. Let us define $s$-regions as follows. The $0$th $s$-region is the region from the beginning to the first copy of $s$. The $c$th $s$-region is the region between the $c$th and $c+1$-st copy of $s$. Let us denote the $c$th $s$-region by $s^{(c)}$. Then, $i$ and $j$ first meet at the end of $s^{(m-1)}$ in $\Bar{t}$.

        We now show that for any $c<m$, there is $\ell\geq 0$ such that $c+k\ell < m$, and the path of $a$ in $s^{(c)}$ of $\Bar{t'}$ coincide with that of $i$ in $s^{(c+k\ell)}$ of $\Bar{t}$. Since $a$ is in a $k$-cycle, it suffices to prove this for $m-k \leq c < m$. First, suppose the last time $a$ hit $s$ immediately before $s^{(m-1)}$ in $\Bar{t'}$ is at the end of $s^{(p)}$. Then, from $s^{(p+1)}$ to $s^{(m-1)}$, the path of $i$ in $\Bar{t}$ coincides with that of $a$ in $\Bar{t'}$, so the statement is true. Our job would be done if we are lucky and $p < m-k$. Suppose we are not quite lucky, then in $\Bar{t'}$ at the end of $s^{(p)}$, $a$ must enter in row $r+1$ instead of $r$, meaning $i$ must enter in row $r$. However, this is not possible, so we are indeed lucky.

        The analogous statement is true for $b$ and $j$: for any $c<m$, there is $h \geq 0$ such that $c+(n-k)h < m$, and the path of $b$ in $s^{(c)}$ of $\Bar{t'}$ coincide with that of $j$ in $s^{(c+(n-k)h)}$ of $\Bar{t}$.

        Now suppose that $a$ and $b$ first meet before $s^{(m-1)}$ in $\Bar{t'}$. Suppose they meet at some segment $s'$ in $s^{(u)}$ immediately before they meet again in $s^{(m-1)}$. Recall that in $s^{(m-1)}$, $a$ hits $s$ in row $r$, and $b$ hits $s$ in row $r+1$. Thus, in $s^{(u)}$, $a$ exits $s'$ in some row $r'$ and $b$ exits in row $r'+1$. Then, in $\Bar{t}$, there exists $\ell$ and $h$ such that in $s^{(u+k\ell)}$, $i$ exits $s'$ in row $r'$, and in $s^{(u+(n-k)h)}$, $j$ exits $s'$ in row $r'+1$. Note that $\ell + h \geq 1$.

        We now show that this is impossible in $\Bar{t}$ and hence completes the proof. In $s^{(u+(n-k)h)}$, $j = w^k(i)$ exits $s'$ in row $r'+1$. Thus, in $s^{(u)}$, $w^{k - (n-k)h}(i) = w^{(h+1)k}(i)$ exits $s'$ in row $r'+1$. In addition, since $u + (n-k)h < m$, we have in $s^{(u+(n-k)h)}$, $i$ is above $j = w^k(i)$. Then, in $s^{(u+(n-k-1)h)}$, we have $w^k(i)$ is above $w^{2k}(i)$ in addition to $i$ above $w^k(i)$. Hence, repeating this argument, in $s^{(u)}$, we have $i$ above $w^k(i)$, $w^k(i)$ above $w^{2k}(i)$, $\cdots$, $w^{hk}(i)$ above $w^{(h+1)k}(i)$. Similarly, since $i$ exits $s'$ in row $r'$ in $s^{(u + k\ell)}$, we also have $w^{-\ell k}(i)$ exits $s'$ in row $r'$ in $s^{(u)}$. Also, in $s^{(u)}$, we have $w^{-\ell k}(i)$ above $w^{(-\ell+1) k}(i)$, $w^{(-\ell+1) k}(i)$ above $w^{(-\ell+2) k}(i)$, $\cdots$, $w^{-k}(i)$ above $i$.

        However, since $\ell + h \geq 1$, either $i$ or $j$ is not one of $w^{-\ell k}(i)$ and $w^{(h+1)k}(i)$. In $s^{(u)}$ after $s'$, this strand has to be above $w^{(h+1)k}(i)$ in row $r'+1$ and below $w^{-\ell k}(i)$ in row $r'$, which is impossible.
    \end{proof}

    \begin{proof}[Proof of Theorem \ref{thm:n-k,k}]
        Propositions \ref{prop:defined} and \ref{prop:inject} and Lemma \ref{lem:coef-comp} together complete the proof for $n-k\neq k$. Now let us explain quickly how to modify $\psi$ when $n-k= k$. We only need to modify the set $A$ to be
        \[
        A = \{(t,i)\in T_\pi \times [n]: c(w(t)) = (n), i < w(t)^k(i)\}.
        \]
        The reason is if $j = w(t)^k(i)$, then $i = w(t)^k(j)$. Keeping only one of them means that we take exactly $\dfrac{n}{2}$ values in $[n]$, which is fortunately all we need. The map $\psi$ is the same. One technicality is that $w(t')$ has two $k$-cycles, so similar to the proof of Proposition \ref{prop:defined}, we explicitly pick $a$ to be the strand entering $s$ at the same row as $i$.
    \end{proof}

\section*{AI Disclosure}

    AI and AI-assisted tools were not used for this research. GPT-6 Astra was used to draw figures.

\bibliography{bibliography}
\bibliographystyle{alpha}

\end{document}